\documentclass[12pt]{amsart}

\usepackage{amsmath,amssymb,amsthm} 
\usepackage{mathtools} 
\usepackage{stmaryrd} 
\usepackage{mathcomp} 
\usepackage{type1cm} 
\usepackage{bm} 
\usepackage{geometry} 

\usepackage{graphicx} 
\usepackage[table]{xcolor} 


\usepackage{ascmac} 
\usepackage{framed} 
\usepackage[normalem]{ulem} 
\usepackage{cancel} 
\usepackage{enumitem} 
\usepackage{pxrubrica} 

\usepackage{float} 
\usepackage[all]{xy} 
\usepackage{tikz} 
\usetikzlibrary{intersections,calc,arrows.meta}

\usepackage{tcolorbox} 
\tcbuselibrary{skins,breakable} 

\usepackage{longtable} 

\usepackage[hidelinks]{hyperref} 
 
\usepackage{arydshln}

\allowdisplaybreaks[2] 

\DeclareMathOperator{\Nor}{Nor}

\DeclareMathOperator{\ord}{ord} 
 
\DeclareMathOperator{\Gal}{Gal} 
\let\Re\relax 
\DeclareMathOperator{\Re}{Re}

\newcommand{\Z}{\mathbb{Z}} 
\newcommand{\Q}{\mathbb{Q}} 
 
\newcommand{\Qab}{\mathbb{Q}^{\mathrm{ab}}} 
\newcommand{\QB}{\overline{\mathbb{Q}}} 
\newcommand{\R}{\mathbb{R}} 
\newcommand{\C}{\mathbb{C}}

\newcommand{\p}{\mathfrak p}

\newcommand{\f}{\frac}

\renewcommand{\phi}{\varphi}

\renewcommand{\O}{\mathcal{O}}

\newtheorem{Theorem}{Theorem}[section] 
\newtheorem{Proposition}[Theorem]{Proposition} 
\newtheorem{Lemma}[Theorem]{Lemma}

\newtheorem{Fact}[Theorem]{Fact} 
\theoremstyle{definition}

\newtheorem*{aiusestatement}{AI use statement}
\theoremstyle{plain}
\title[The Northcott number of $\Qab\setminus\mu$]{The Northcott number of $\Qab\setminus\mu$}
\author{Masao Okazaki}
\subjclass[2020]{Primary 11G50}
\keywords{Weil height, Northcott number, maximal abelian extension of $\Q$}

\begin{document}
\begin{abstract}
We prove that $\Nor_h(\Qab\setminus\mu)=\f{\log 7}{12}$.
\end{abstract}
\maketitle

\section{Introduction}

Let $\QB$ be the algebraic closure of $\Q$ in $\C$, $\Qab$ the maximal abelian extension of $\Q$ in $\QB$, and $\mu$ the set of roots of unity in $\QB$.
We also let $h$ be the absolute logarithmic Weil height on $\QB$.
For $S\subseteq\QB$, Vidaux and Videla in \cite[p.59]{VV} defined the \emph{Northcott number of $S$} as
\[
 \Nor_h(S)=\inf\{C>0:\#\{x\in S:h(x)<C\}=\infty\},
 \qquad \inf\varnothing=\infty.
\]

Our main theorem is the following. 
\begin{Theorem}\label{main}
We have $\Nor_h(\Qab\setminus\mu)=\f{\log 7}{12}$.
\end{Theorem}

Amoroso and Dvornicich proved that $\f{\log 5}{12}\le\Nor_h(\Qab\setminus\mu)\le\f{\log 7}{12}$.
They gave an example of height $\f{\log 7}{12}$ and obtained the upper bound by multiplying the example by roots of unity \cite[Theorem 1 and Section 3, p.271]{AD}. 
Ishak, Mossinghoff, Pinner, and Wiles raised the lower bound to $0.155097$ \cite[Theorems 1 and 2]{IMPW}.

\section{Heights and cyclotomic fields}\label{Pre}
Let $K$ be a number field.
We denote by $M_K$ the set of all places of $K$.
For a finite place $v$, let $\mathfrak p$ be the corresponding nonzero prime ideal of the ring of integers of $K$, and let $p$ be the rational prime below $\mathfrak p$.
For each $a\in K^\times$, we denote by $\ord_{\mathfrak p}(a)$ the exponent of $\mathfrak p$ in the fractional ideal $(a)$ and set
\[
 |0|_v=0,\qquad
 |a|_v=p^{-\ord_{\mathfrak p}(a)/\ord_{\mathfrak p}(p)}
 \quad(a\ne0).
\]
Then $|p|_v=p^{-1}$, and $|\cdot|_v$ extends the $p$-adic absolute value.
An infinite place $v$ corresponds to a real embedding or to a pair of complex conjugate embeddings.
We use the usual absolute value under an embedding corresponding to $v$.

For each $v\in M_K$, we denote by $K_v$ and $\Q_v$ the completions of $K$ and $\Q$ for $|\cdot|_v$, respectively.
Thus $\Q_v=\Q_p$ if $v$ is a place above $p$, and $\Q_v=\R$ if $v$ is an infinite place.
We have $[K_v:\Q_v]=1$ at a real place and $[K_v:\Q_v]=2$ at a complex place.
For each $(a,b)\in K^2\setminus\{(0,0)\}$, we set
\begin{equation}\label{Weil}
 h(a,b)=\sum_{v\in M_K}\f{[K_v:\Q_v]}{[K:\Q]}
             \log\left(\max\{|a|_v,|b|_v\}\right).
\end{equation}
For each $a\in K$, we set $h(a)=h(1,a)$.
By \eqref{Weil}, we have $h(a)\ge0$ for each $a\in K$ and $h(0)=0$.

\begin{Fact}\label{Sekikoshiki}
For each $a\in K^\times$, we have $|a|_v=1$ at all but finitely many places and
\[
 \sum_{v\in M_K}\f{[K_v:\Q_v]}{[K:\Q]}\log|a|_v=0 .
\]
If $L/K$ is a finite extension, then $\sum_{w\mid v}[L_w:K_v]=[L:K]$ for each $v\in M_K$.
\end{Fact}
The normalized absolute value at $v$ in \cite[1.3.6]{BG} is $|\cdot|_v^{[K_v:\Q_v]/[K:\Q]}$ in our notation.
With this normalization, the product formula in logarithmic form and the local degree formula give Fact~\ref{Sekikoshiki} \cite[Corollary 1.3.2 and Proposition 1.4.4]{BG}.
In particular, applying the local degree formula to $K/\Q$ at the infinite place of $\Q$ gives $\sum_{v\mid\infty}[K_v:\Q_v]=[K:\Q]$.
The expression in \eqref{Weil} is the absolute logarithmic height of $(a:b)$ and is independent of the choice of $K$ \cite[Lemma 1.5.2 and Definition 1.5.4]{BG}.

We use the following properties of $h$.
\begin{itemize}
\item For each $a,b\in K$ with $b\ne0$, we have $h(a,b)=h(a/b,1)$ by invariance under scalar multiplication \cite[Lemma 1.5.3]{BG}.
By \eqref{Weil}, we have $h(a/b,1)=h(1,a/b)=h(a/b)$.
\item For each $a\in K^\times$ and each $k\in\Z_{>0}$, we have $h(a^k)=kh(a)$ and $h(1/a)=h(a)$ \cite[Lemma 1.5.18]{BG}.
The power identity also holds for $a=0$ since $h(0)=0$.
For each $a,b\in K$, we have $h(ab)\le h(a)+h(b)$ since $\max\{1,st\}\le\max\{1,s\}\max\{1,t\}$ for $s,t\ge0$.
\item For each $a\in K$ and each $\xi\in\mu$, we have $h(\xi a)=h(a)$ since $|\xi|_v=1$ at every place of a number field containing $a$ and $\xi$.
For each $a\in K$ and each $\Q$-automorphism $\rho$ of $K$, we have $h(\rho(a))=h(a)$ by Galois invariance \cite[Proposition 1.5.17]{BG}.
\end{itemize}

\begin{Fact}\label{North}
For each number field $K$ and each $C\in\R$, the set $\{a\in K:h(a)\le C\}$ is finite.
For each $a\in\QB$, we have $h(a)=0$ if and only if $a\in\{0\}\cup\mu$.
\end{Fact}
The first assertion follows from Northcott's theorem \cite[Theorem 1.6.8]{BG}, since $[\Q(a):\Q]\le[K:\Q]$ for each $a\in K$.
For the second assertion, we have $h(0)=0$, and for $a\ne0$ Kronecker's theorem gives $h(a)=0$ if and only if $a\in\mu$ \cite[Theorem 1.5.9]{BG}.

For each $m\in\Z_{>0}$, we set $\zeta_m=\exp(2\pi i/m)$.

\begin{Lemma}\label{IMPW}
\leavevmode
\begin{enumerate}[label=\textup{(\roman*)}]
\item If $a\in\Qab$ and $0<h(a)<\f{\log 7}{12}$, then there exist $\xi\in\mu$ and $m\in\Z_{>0}$ such that $\xi a\in\Q(\zeta_m)$ and $\gcd(m,6)=1$.
\item If $a\in\Q(\zeta_m)^\times$ and $h(a)<\f{\log 7}{12}$, then $|\tau(a)|=1$ for each embedding $\tau:\Q(\zeta_m)\hookrightarrow\C$.
\item Suppose that $3\nmid m$ and set $F=\Q(\zeta_m)$.
Let $\sigma$ be the automorphism of $F$ such that $\sigma(\zeta_m)=\zeta_m^3$.
For each $a\in F$ and each finite place $v$ of $F$, we have
\begin{equation}\label{Goudou}
 |a^3-\sigma(a)|_v\le |3|_v\max\{1,|a|_v\}^3\max\{1,|\sigma(a)|_v\}.
\end{equation}
\end{enumerate}
\end{Lemma}

\begin{proof}
For (i), suppose that $a\in\Qab$ and $0<h(a)<\f{\log 7}{12}$.
By \cite[Section 1, immediately after Theorem 1]{IMPW}, there are $\eta\in\mu$ and $m\in\Z_{>0}$ such that $a/\eta\in\Q(\zeta_m)$ and $\gcd(m,6)=1$.
Take $\xi=\eta^{-1}\in\mu$.

For (ii), let $\tau:\Q(\zeta_m)\hookrightarrow\C$ be an embedding.
Since $\Q(\zeta_m)/\Q$ is Galois and $a\ne0$, we have $\tau(a)\in\Q(\zeta_m)^\times$.
The field $\Q(\zeta_m)$ is abelian over $\Q$, so it is totally real or a totally imaginary quadratic extension of a totally real field \cite[Section 2, before Lemma 2.1]{IMPW}.
Suppose that $|\tau(a)|\ne1$.
We apply Schinzel's bound \cite[Theorem 2, first case of (2)]{Sch} to $X-\tau(a)$.
The height is Galois invariant, so we get
\[
 h(a)=h(\tau(a))\ge\f{1}{2}\log\left(\f{1+\sqrt5}{2}\right)>\f{\log 7}{12}.
\]
This contradicts the assumption that $h(a)<\f{\log 7}{12}$.

For (iii), we take $p=3$ in \cite[Lemma 2.3 (iii)]{IMPW} because $3\nmid m$.
Here $\sigma_3=\sigma$, since each sends $\zeta_m$ to $\zeta_m^3$.
The absolute value at $v$ in \cite[Section 2]{IMPW} is $|\cdot|_v^{[F_v:\Q_v]/[F:\Q]}$ in our notation.
Thus the lemma gives
\[
 |a^3-\sigma(a)|_v^{[F_v:\Q_v]/[F:\Q]}
 \le
 \bigl(|3|_v\max\{1,|a|_v\}^3\max\{1,|\sigma(a)|_v\}\bigr)
 ^{[F_v:\Q_v]/[F:\Q]}.
\]
We take the $([F:\Q]/[F_v:\Q_v])$-th power of each side to get \eqref{Goudou}.
\end{proof}

\section{A height inequality on the unit circle}\label{Tanien}

We set
\[
 R(X)=(X-1)^{32}(X^2-X+1)^5(X^4-X^3+X^2-X+1)\in\Z[X].
\]
The degree of $R$ is $46$.
The first factor vanishes only at $1$.
Note that 
\begin{align*}
 (X+1)(X^2-X+1)&=X^3+1,\\
 (X+1)(X^4-X^3+X^2-X+1)&=X^5+1.
\end{align*}
Thus a root $z$ of the second factor satisfies $z^3=-1$ and $z^6=1$.
A root $z$ of the third factor satisfies $z^5=-1$ and $z^{10}=1$.
Therefore every root of $R$ is a root of unity.

\begin{Lemma}\label{Rnohyoka}
For each $z\in\C$ with $|z|=1$, we have
\[
 7^{283}|R(z)|^{15}<|2-z|^{902}.
\]
\end{Lemma}

\begin{proof}
Let $z\in\C$ satisfy $|z|=1$.
We have $\overline z=z^{-1}$ and $|1-z|\le 1+|z|=2$.
We set $u=|1-z|^2$, so $0\le u\le4$.
By $\overline z=z^{-1}$, we have
\begin{align*}
 u&=(1-z)(1-z^{-1})=2-z-z^{-1},\\
 |2-z|^2&=(2-z)(2-z^{-1})=5-2(z+z^{-1})=1+2u.
\end{align*}
Since $z+z^{-1}=2-u$, we have
\begin{align*}
 \f{z^2-z+1}{z}&=z+z^{-1}-1=1-u,\\
 \f{z^4-z^3+z^2-z+1}{z^2}
 &=(z+z^{-1})^2-(z+z^{-1})-1=u^2-3u+1.
\end{align*}
We set $q(u)=u^2-3u+1$.
Since $|z|=1$, the two identities above give $|z^2-z+1|=|1-u|$ and $|z^4-z^3+z^2-z+1|=|q(u)|$.
Thus the definition of $R$ gives
\[
 |R(z)|=|1-z|^{32}|1-u|^5|q(u)|=u^{16}|1-u|^5|q(u)|.
\]
We set
\[
 J(u)=7^{19}\f{u^{16}|1-u|^5|q(u)|}{(1+2u)^{30}}.
\]
By $1+2u=|2-z|^2$, we have $J(u)=7^{19}|R(z)|/|2-z|^{60}$ and
\[
 \f{J(u)^{15}}{49(1+2u)}
 =\f{7^{283}|R(z)|^{15}}{|2-z|^{902}}.
\]
Thus it suffices to prove $J(u)^{15}/(1+2u)<49$ for $0\le u\le4$.

Let $r_\pm=(3\pm\sqrt5)/2$.
These are the roots of $q$, and we have
\[
 0<\f{2}{7}<r_-<\f{1}{2}<1<2<r_+<4.
\]
The denominator of $J(u)$ is positive on $[0,4]$.
Its numerator is zero exactly when $u=0$, $u=1$, or $q(u)=0$.
Thus $J$ is continuous on $[0,4]$ and positive except at $0,r_-,1,r_+$.
On each open interval where $J(u)>0$, the logarithmic derivative is
\begin{align*}
 \f{J'(u)}{J(u)}
 &=\f{16}{u}+\f{5}{u-1}+\f{2u-3}{q(u)}-\f{60}{1+2u}\\
 &=-\f{(7u-2)(2u-1)(u-2)(u-4)}{u(u-1)(1+2u)q(u)}.
\end{align*}
Thus the only critical points in the interiors of $[0,r_-]$, $[r_-,1]$, and $[1,r_+]$ are $2/7$, $1/2$, and $2$, respectively.
Since $J$ is continuous, it has a maximum on each of these intervals.
On each interval, $J$ is zero at the endpoints and positive inside.
So the maximum is at a point inside the interval, where $J'(u)=0$.
For $r_+<u<4$, all factors in $u(u-1)(1+2u)q(u)$ are positive since $q(u)=(u-r_-)(u-r_+)$, and $(7u-2)(2u-1)(u-2)(u-4)<0$.
Thus $J'(u)>0$ on $(r_+,4)$, so $J$ increases on $[r_+,4]$ by the mean value theorem and continuity.
Hence the maximum of $J$ on $[r_+,4]$ is attained at $4$.

Direct substitution gives $J(1/2)=7^{19}/2^{53}$ and
\begin{align*}
 \f{J(2/7)}{J(1/2)}&=\f{2^{69}5^5 7^7}{11^{29}}<1,\\
 \f{J(2)}{J(1/2)}&=\f{2^{69}}{5^{30}}<1,\\
 \f{J(4)}{J(1/2)}&=\f{5\cdot2^{85}}{3^{55}}<\f{9}{8}.
\end{align*}
On the first three intervals, the maxima computed above give $J(u)\le J(1/2)$.
Since $1+2u\ge1$, we have
\[
 \f{J(u)^{15}}{1+2u}\le J(1/2)^{15}
 \qquad (0\le u\le r_+).
\]
On $[r_+,4]$, we have $J(u)\le J(4)<(9/8)J(1/2)$ and $1+2u\ge1+2r_+=4+\sqrt5>6$.
Since $(9/8)^{15}<6$, we obtain
\[
 \f{J(u)^{15}}{1+2u}<\f{(9/8)^{15}}{6}J(1/2)^{15}<J(1/2)^{15}
 \qquad (r_+\le u\le4).
\]
Since $7^{283}<2^{795}$, we have $J(1/2)^{15}=7^{285}/2^{795}<49$, which proves the desired bound on $[0,4]$.
\end{proof}

\begin{Lemma}\label{Taniennotakasa}
Let $\beta\in\QB^\times\setminus\mu$ and suppose that $|\tau(\beta)|=1$ for each embedding $\tau:\Q(\beta)\hookrightarrow\C$.
Then we have
\[
 902h(2-\beta)-212h(\beta)>283\log 7 .
\]
\end{Lemma}

\begin{proof}
Let $K$ be a number field containing $\beta$.
Since $\beta\notin\mu$ and every root of $R$ is a root of unity, we have $R(\beta)\ne0$.
\begin{itemize}
\item Let $v$ be a finite place of $K$.
Every nonzero integer has nonnegative order at the prime ideal corresponding to $v$, so its absolute value at $v$ is at most $1$.
In particular, $|2|_v\le1$.
Applying the ultrametric inequality to $2-\beta$ and to $\beta=2-(2-\beta)$ gives
\begin{align*}
 |2-\beta|_v&\le\max\{|2|_v,|\beta|_v\}\le\max\{1,|\beta|_v\},\\
 |\beta|_v&\le\max\{|2|_v,|2-\beta|_v\}\le\max\{1,|2-\beta|_v\}.
\end{align*}
Taking the maximum with $1$ in each bound gives
\[
 \max\{1,|2-\beta|_v\}\le\max\{1,|\beta|_v\}
 \le\max\{1,|2-\beta|_v\},
\]
so the maxima are equal.
Each nonzero term of $R(\beta)$ has the form $a_j\beta^j$ with $a_j\in\Z$ and $0\le j\le46$.
Since $|a_j|_v\le1$, the absolute value of this term is at most $|\beta|_v^j$.
\[
 |\beta|_v^j\le\max\{1,|\beta|_v\}^j\le\max\{1,|\beta|_v\}^{46}.
\]
By the ultrametric inequality, we have $|R(\beta)|_v\le\max\{1,|\beta|_v\}^{46}$.
Since $15\deg R=902-212$ and $\max\{1,|2-\beta|_v\}=\max\{1,|\beta|_v\}$, we obtain
\[
 |R(\beta)|_v^{15}\le\f{\max\{1,|2-\beta|_v\}^{902}}{\max\{1,|\beta|_v\}^{212}}.
\]
\item Let $v$ be an infinite place of $K$ and let $\tau:K\hookrightarrow\C$ be an embedding corresponding to $v$.
The restriction of $\tau$ to $\Q(\beta)$ is an embedding, so $|\beta|_v=|\tau(\beta)|=1$ by hypothesis.
The triangle inequality gives $2\le|2-\tau(\beta)|+|\tau(\beta)|$, so $|2-\beta|_v=|2-\tau(\beta)|\ge1$.
Since $R$ has integer coefficients, we have $\tau(R(\beta))=R(\tau(\beta))$.
Applying Lemma~\ref{Rnohyoka} to $z=\tau(\beta)$ gives
\[
 7^{283}|R(\beta)|_v^{15}<|2-\beta|_v^{902}
       =\f{\max\{1,|2-\beta|_v\}^{902}}{\max\{1,|\beta|_v\}^{212}}.
\]
\end{itemize}
Both sides of the bounds for $|R(\beta)|_v^{15}$ at finite places and $7^{283}|R(\beta)|_v^{15}$ at infinite places are positive since $R(\beta)\ne0$ and the maxima are at least $1$.
The inequality $|2-\beta|_v\ge1$ at an infinite place shows that $2-\beta\ne0$.
By Fact~\ref{Sekikoshiki}, each of $R(\beta)$, $\beta$, and $2-\beta$ has absolute value $1$ at all but finitely many places.
For each $v$, we take logarithms and multiply the inequality by $[K_v:\Q_v]/[K:\Q]$.
Only finitely many terms are nonzero, so we can add the inequalities.
The sum gives a strict inequality because the inequality is strict at every infinite place.
The term $283\log 7$ appears only at the infinite places.
The coefficients at these places add up to $1$ by $\sum_{v\mid\infty}[K_v:\Q_v]=[K:\Q]$.
By \eqref{Weil}, the sums of $\log\max\{1,|2-\beta|_v\}$ and $\log\max\{1,|\beta|_v\}$ with these coefficients are $h(2-\beta)$ and $h(\beta)$, respectively.
Thus we obtain
\[
 283\log 7+15\sum_{v\in M_K}\f{[K_v:\Q_v]}{[K:\Q]}\log|R(\beta)|_v
 <902h(2-\beta)-212h(\beta).
\]
By Fact~\ref{Sekikoshiki}, the weighted sum of $\log|R(\beta)|_v$ is zero, so $902h(2-\beta)-212h(\beta)>283\log 7$.
\end{proof}

\section{The lower bound}\label{Kakai}

\begin{Lemma}\label{Bekikon}
Let $m\in\Z_{>0}$ satisfy $\gcd(m,6)=1$, set $F=\Q(\zeta_m)$, and let $\sigma\in\Gal(F/\Q)$ be given by $\sigma(\zeta_m)=\zeta_m^3$.
Let $\alpha\in F$ satisfy $h(\alpha)>0$, and suppose that $\beta\in F\cap\mu$ satisfies
\begin{equation}\label{rel}
 \f{\sigma(\alpha)}{\alpha^3}=\f{2\beta-1}{2-\beta}.
\end{equation}
Then $h(\alpha)\ge\f{\log 8}{10}$.
\end{Lemma}

\begin{proof}
Let $n$ be the order of $\beta$.
If $\beta=\pm1$, then \eqref{rel} gives $\sigma(\alpha)=\pm\alpha^3$, so $h(\alpha)=3h(\alpha)$.
This contradicts $h(\alpha)>0$.
Thus $n>2$.

Since $m$ is odd, we have $\beta=\pm\zeta_m^j$ for some $j\in\Z$ with $0\le j<m$ \cite[Chapter 2, Corollary 3, p.14]{Mar}.
Thus $\beta^{2m}=1$, so $n\mid2m$.
Since $\sigma$ fixes $\pm1$ and $\sigma(\zeta_m)=\zeta_m^3$, we have
\[
 \sigma(\beta)=\pm\zeta_m^{3j}=(\pm\zeta_m^j)^3=\beta^3.
\]
Since $\gcd(m,6)=1$, we have $3\nmid 2m$ and $4\nmid 2m$.
Thus $n\mid 2m$ gives $3\nmid n$ and $4\nmid n$, so $\gcd(n,12)\le2$.
We set
\[
 c=(2\beta-1)^3(2\beta^3-1),\qquad d=(2-\beta)^3(2-\beta^3).
\]
Since $|\beta|=|\beta^3|=1$, neither $\beta$ nor $\beta^3$ is $1/2$ or $2$.
So $c$ and $d$ are nonzero.
We have
\begin{equation}
 \f{\sigma^2(\alpha)}{\alpha^9}
 =\left(\f{\sigma(\alpha)}{\alpha^3}\right)^3
  \sigma\left(\f{\sigma(\alpha)}{\alpha^3}\right)
 =\f{c}{d}, \label{sigma2}
\end{equation}
where the last equality uses the assumed relation and $\sigma(\beta)=\beta^3$.

Since $\beta^n=1$, the element $\beta$ is an algebraic integer, so $c$ and $d$ are algebraic integers.
Suppose that a prime ideal $\p$ of the ring of integers $\O$ of $F$ divides both $c$ and $d$.
Let $\O/\p$ be the residue field at $\p$.
Then $\beta^e+\p=2+\p$ and $2\beta^f+\p=1+\p$ for some $e,f\in\{1,3\}$.
Thus $\beta^{e+f}+\p=1+\p$, and since $e+f$ divides $12$, we have $\beta^{12}+\p=1+\p$.
We also have $\beta^n+\p=1+\p$, so the order of $\beta+\p$ divides $\gcd(n,12)\le2$.
It follows that $2+\p=\beta^e+\p$ is $1+\p$ or $-1+\p$ in the residue field.
Since $2+\p\ne1+\p$ in a field, the residue field has characteristic $3$.

The residue field of the prime below $\p$ in $\Q(\beta)$ is a subfield of $\O/\p$.
So it also has characteristic $3$.
Since $3\nmid n$, the reduction of $\beta$ at that prime has order $n$ \cite[Chapter I, Section 10, proof of Proposition 10.3, p.62]{Neu}.
Thus $\beta+\p$ also has order $n>2$, a contradiction.
This proves that $c$ and $d$ have no common prime ideal divisor.

Since $c$ and $d$ are algebraic integers, we have $|c|_v\le1$ and $|d|_v\le1$ for each finite place $v$.
If $|c|_v<1$ and $|d|_v<1$, then the prime ideal corresponding to $v$ divides both $c$ and $d$.
Thus $\max\{|c|_v,|d|_v\}=1$ for each finite place $v$.
For each $z\in\C$ with $|z|=1$, we have
\[
 |2z-1|^2=4|z|^2-4\Re(z)+1=5-4\Re(z)
 =4-4\Re(z)+|z|^2=|2-z|^2 .
\]
For each embedding $\tau:F\hookrightarrow\C$, we can apply this equality to $z=\tau(\beta)$ and $z=\tau(\beta^3)$, giving $|\tau(c)|=|\tau(d)|$.
Thus at each infinite place $v$ the local maximum in $h(c,d)$ is $|d|_v$.
There are $[F_v:\Q_v]$ embeddings corresponding to $v$.
They all give the same absolute value.
By \eqref{Weil} and the formula $h(c/d)=h(c,d)$, we have
\begin{align*}
 h\left(\f{c}{d}\right)&=h(c,d)\\
 &=\f{1}{[F:\Q]}\sum_{v\mid\infty}[F_v:\Q_v]\log|d|_v\\
 &=\f{1}{[F:\Q]}\sum_{\tau:F\hookrightarrow\C}\log|\tau(d)|.
\end{align*}
By $d=(2-\beta)^3(2-\beta^3)$ and $\beta^3=\sigma(\beta)$, we have
\[
 \log|\tau(d)|=3\log|2-\tau(\beta)|+\log|2-(\tau\circ\sigma)(\beta)|.
\]
The map $\tau\mapsto\tau\circ\sigma$ permutes the embeddings, with inverse $\tau\mapsto\tau\circ\sigma^{-1}$.
Thus
\[
 \sum_{\tau:F\hookrightarrow\C}\log|\tau(d)|=4\sum_{\tau:F\hookrightarrow\C}\log|2-\tau(\beta)|.
\]
Since $2-\beta$ is an algebraic integer, its finite-place terms in $h(2-\beta)$ are zero.
For each $\tau:F\hookrightarrow\C$, the inequality $|2-\tau(\beta)|\ge 2-|\tau(\beta)|=1$ gives $\log\left(\max\{1,|2-\tau(\beta)|\}\right)=\log|2-\tau(\beta)|$.
Thus \eqref{Weil} gives
\begin{equation}\label{hcd}
 h(2-\beta)=\f{1}{[F:\Q]}\sum_{\tau:F\hookrightarrow\C}\log|2-\tau(\beta)|,\qquad
 h\left(\f{c}{d}\right)=4h(2-\beta).
\end{equation}

For each $z\in\C$ with $|z|=1$, we have $|1-z|^2=2-2\Re(z)$ and $|2-z|^2=5-4\Re(z)$.
Thus, by the arithmetic--geometric mean inequality, we have
\[
 |2-z|^2=1+2|1-z|^2\ge\sqrt8\,|1-z|.
\]
Since $\beta\ne1$, we have $\tau(\beta)\ne1$ for each embedding $\tau:F\hookrightarrow\C$.
We apply the inequality with $z=\tau(\beta)$, take logarithms, and sum over the embeddings to obtain
\[
 \f{2}{[F:\Q]}\sum_{\tau:F\hookrightarrow\C}\log|2-\tau(\beta)|
 \ge\f{1}{2}\log 8+\f{1}{[F:\Q]}\sum_{\tau:F\hookrightarrow\C}\log|1-\tau(\beta)|.
\]
The last sum is $\log|N_{F/\Q}(1-\beta)|$ since
\[
 N_{F/\Q}(1-\beta)=\prod_{\tau:F\hookrightarrow\C}(1-\tau(\beta)).
\]
Since $1-\beta$ is a nonzero algebraic integer, $N_{F/\Q}(1-\beta)$ is a nonzero integer.
Thus $\log|N_{F/\Q}(1-\beta)|\ge0$.
Combining this with \eqref{hcd}, we obtain
\[
 2h(2-\beta)\ge\f{1}{2}\log 8+\f{1}{[F:\Q]}\log|N_{F/\Q}(1-\beta)|
 \ge\f{1}{2}\log 8.
\]
Finally, by \eqref{sigma2}, \eqref{hcd}, and $h(x/y)\le h(x)+h(y)$, we have
\begin{align*}
 \log 8\le4h(2-\beta)=h\left(\f{c}{d}\right)
 &=h\left(\f{\sigma^2(\alpha)}{\alpha^9}\right)\\
 &\le h(\sigma^2(\alpha))+h(\alpha^9)=10h(\alpha).
\end{align*}
Here $h(x/y)\le h(x)+h(y)$ follows from $h(x/y)\le h(x)+h(1/y)$ and $h(1/y)=h(y)$.
The last line uses invariance under $\sigma^2$ and $h(\alpha^9)=9h(\alpha)$.
\end{proof}

\begin{Proposition}\label{Enbuntai}
Let $m\in\Z_{>0}$ satisfy $\gcd(m,6)=1$ and let $F=\Q(\zeta_m)$.
For each $x\in F^\times\setminus\mu$, we have $h(x)\ge\f{\log 7}{12}$.
\end{Proposition}

\begin{proof}
\emph{Step 1. The least positive height and the element $\beta$.}
Suppose that there exists $x\in F^\times\setminus\mu$ with $h(x)<\f{\log 7}{12}$.
By Fact~\ref{North}, $h(x)>0$ and the set $\{y\in F:0<h(y)\le h(x)\}$ is finite.
The set contains $x$.
Take $\alpha$ in this set with the smallest height.
Then $\alpha$ has least positive height in $F$ and $0<h(\alpha)<\f{\log 7}{12}$.

Let $\sigma$ be the automorphism of $F$ such that $\sigma(\zeta_m)=\zeta_m^3$ as in Lemma~\ref{IMPW}(iii).
We set $a=\alpha^3$ and $b=\sigma(\alpha)$.
Since $h(\alpha)>0$ and $h(0)=0$, we have $\alpha\ne0$, so $a,b\in F^\times$.
By Lemma~\ref{IMPW}(ii) applied to $\alpha$, for each embedding $\tau:F\hookrightarrow\C$ we have
\[
 |\tau(a)|=|\tau(\alpha)|^3=1,\qquad
 |\tau(b)|=|(\tau\circ\sigma)(\alpha)|=1,
\]
where $\tau\circ\sigma$ is also an embedding of $F$ into $\C$.
Expanding the squared absolute values gives
\begin{align*}
 |\tau(a+2b)|^2&=|\tau(a)|^2+4|\tau(b)|^2+4\Re\left(\tau(a)\overline{\tau(b)}\right),\\
 |\tau(2a+b)|^2&=4|\tau(a)|^2+|\tau(b)|^2+4\Re\left(\tau(a)\overline{\tau(b)}\right).
\end{align*}
Both right-hand sides are $5+4\Re\left(\tau(a)\overline{\tau(b)}\right)\ge1$, since $\left|\tau(a)\overline{\tau(b)}\right|=1$.
Thus $a+2b$ and $2a+b$ are nonzero.
We set
\[
 \beta=\f{a+2b}{2a+b}\in F^\times.
\]
For each $\tau:F\hookrightarrow\C$, we have $|\tau(\beta)|=|\tau(a+2b)|/|\tau(2a+b)|=1$.
In particular, for each infinite place $v$ of $F$, we have $|a|_v=|b|_v=|\beta|_v=1$.

\emph{Step 2. The height of $2-\beta$.}
By the definition of $\beta$, we have
\begin{equation}\label{2-beta}
 2-\beta=\f{2(2a+b)-(a+2b)}{2a+b}=\f{3a}{2a+b}=\f{a}{(2a+b)/3}.
\end{equation}
\begin{itemize}
\item For each infinite place $v$, by the triangle inequality, we have $\left|(2a+b)/3\right|_v\le(2|a|_v+|b|_v)/3=1$.
Since $|a|_v=1$, we have 
\begin{equation}\label{infinab}
\max\{|a|_v,\left|(2a+b)/3\right|_v\}=1.
\end{equation}
\item For each finite place $v$, we apply \eqref{Goudou} to $\alpha$ and divide by $|3|_v$ to get
\[
 \left|\f{b-a}{3}\right|_v
 =\f{|a-b|_v}{|3|_v}\le\max\{1,|\alpha|_v\}^3\max\{1,|b|_v\}.
\]
We also have
\[ 
 |a|_v=|\alpha|_v^3\le\max\{1,|\alpha|_v\}^3
 \le\max\{1,|\alpha|_v\}^3\max\{1,|b|_v\}.
\] 
Since $(2a+b)/3=a+(b-a)/3$, the ultrametric inequality gives
\[
 \left|\f{2a+b}{3}\right|_v
 \le\max\left\{|a|_v,\left|\f{b-a}{3}\right|_v\right\}
 \le\max\{1,|\alpha|_v\}^3\max\{1,|b|_v\}.
\]
Thus we have
\begin{equation}\label{finbound}
 \max\left\{|a|_v,\left|\f{2a+b}{3}\right|_v\right\}\le\max\{1,|\alpha|_v\}^3\max\{1,|b|_v\}.
\end{equation}
\end{itemize}
The first equality below uses \eqref{2-beta} and $h(x/y)=h(x,y)$ for $y\ne0$.
The second uses \eqref{Weil} and \eqref{infinab}.
\[
 h(2-\beta)=h\left(a,\f{2a+b}{3}\right)
 =\sum_{v\nmid\infty}\f{[F_v:\Q_v]}{[F:\Q]}\log\left(\max\{|a|_v,\left|(2a+b)/3\right|_v\}\right).
\]
Thus, by \eqref{finbound}, we have
\begin{align}
 h(2-\beta)&\le\sum_{v\nmid\infty}\f{[F_v:\Q_v]}{[F:\Q]}
 \left(3\log\left(\max\{1,|\alpha|_v\}\right)+\log\left(\max\{1,|b|_v\}\right)\right)\notag\\
 &=3h(\alpha)+h(b)\notag\\
 &=4h(\alpha). \label{Yonbai}
\end{align}
The infinite-place terms in $h(\alpha)$ and $h(b)$ are zero since $|\alpha|_v=|b|_v=1$ for each infinite place $v$.
The last equality follows from $h(b)=h(\sigma(\alpha))=h(\alpha)$.

\emph{Step 3. The contradiction.}
If $\beta\in\mu$, then the definition of $\beta$ gives
\[
 \f{\sigma(\alpha)}{\alpha^3}=\f{b}{a}=\f{2\beta-1}{2-\beta}.
\]
Lemma~\ref{Bekikon} gives $h(\alpha)\ge\f{\log 8}{10}>\f{\log 7}{12}$, a contradiction.

Suppose that $\beta\notin\mu$.
Since $\beta\ne0$, Fact~\ref{North} gives $h(\beta)>0$.
Since $\beta\in F$ and $\alpha$ has least positive height in $F$, we have $h(\beta)\ge h(\alpha)$.
Since $F/\Q(\beta)$ is an algebraic extension, each embedding of $\Q(\beta)$ into $\C$ extends to $F$.
Thus all conjugates of $\beta$ have absolute value $1$ by the equality $|\tau(\beta)|=1$ for embeddings of $F$.
By Lemma~\ref{Taniennotakasa}, \eqref{Yonbai}, and $h(\beta)\ge h(\alpha)$, we have
\begin{align*}
 283\log 7&<902h(2-\beta)-212h(\beta)\\
 &\le 12\cdot283\,h(\alpha).
\end{align*}
Dividing by $12\cdot283$ gives $h(\alpha)>\f{\log 7}{12}$.
This contradicts the assumption that $0<h(\alpha)<\f{\log 7}{12}$.
\end{proof}

\section{Proof of the main theorem}

\begin{proof}[Proof of Theorem~\ref{main}]
Suppose that $x\in\Qab$ satisfies $0<h(x)<\f{\log 7}{12}$.
By Lemma~\ref{IMPW}(i), there exist $\xi\in\mu$ and $m\in\Z_{>0}$ such that $\xi x\in\Q(\zeta_m)$ and $\gcd(m,6)=1$.
Since $h(\xi x)=h(x)>0$, we have $\xi x\in\Q(\zeta_m)^\times\setminus\mu$ by Fact~\ref{North}.
Proposition~\ref{Enbuntai} gives $h(\xi x)\ge\f{\log 7}{12}$, a contradiction.
Thus, by Fact~\ref{North}, we have $\{a\in\Qab\setminus\mu:h(a)<C\}=\{0\}$ for each $0<C\le\f{\log 7}{12}$.
This completes the proof. 
\end{proof}

\begin{aiusestatement}
I received help from my dear friends GPT-6.2 Astra and Sol at every stage of this work, including developing the proofs, checking the arguments, and writing the manuscript in English.
I take full responsibility for the mathematical content of this paper.
\end{aiusestatement}


\begin{thebibliography}{IMPW10}

\bibitem[AD00]{AD}
F. Amoroso, R. Dvornicich, \emph{A lower bound for the height in abelian extensions}, J. Number Theory \textbf{80} (2000), no. 2, 260--272.

\bibitem[BG06]{BG}
E. Bombieri, W. Gubler, Heights in Diophantine Geometry, New Mathematical Monographs, 4. Cambridge University Press, Cambridge, 2006.

\bibitem[IMPW10]{IMPW}
M. I. M. Ishak, M. J. Mossinghoff, C. Pinner, B. Wiles, \emph{Lower bounds for heights in cyclotomic extensions}, J. Number Theory \textbf{130} (2010), no. 6, 1408--1424.

\bibitem[Mar18]{Mar}
D. A. Marcus, Number Fields, 2nd ed., Universitext. Springer, 2018.

\bibitem[Neu99]{Neu}
J. Neukirch, \emph{Algebraic Number Theory}, Springer-Verlag, Berlin, 1999.

\bibitem[Sch73]{Sch}
A. Schinzel, \emph{On the product of the conjugates outside the unit circle of an algebraic number}, Acta Arith. \textbf{24} (1973), no. 4, 385--399.

\bibitem[VV16]{VV}
X. Vidaux, C. R. Videla, \emph{A note on the Northcott property and undecidability}, Bull. Lond. Math. Soc. \textbf{48} (2016), no. 1, 58--62.

\end{thebibliography}
\end{document}